\documentclass[11pt,reqno]{amsart}
\usepackage{amsmath,amssymb,amsthm,mathtools}
\usepackage[a4paper,margin=0.8in]{geometry}
\usepackage{xcolor}
\definecolor{refblue}{RGB}{0,56,160}
\definecolor{resultred}{RGB}{175,0,0}
\usepackage[colorlinks=true,citecolor=refblue,linkcolor=resultred,urlcolor=refblue]{hyperref}
\hypersetup{pdftitle={A noncommutative trapezoid inequality with applications to Heinz differences},pdfauthor={Mohammad Sababheh and Jean-Christophe Bourin}}
\allowdisplaybreaks[3]
\makeatletter
\def\thm@space@setup{%
  \thm@preskip=12pt plus 2pt minus 1pt
  \thm@postskip=\thm@preskip}
\makeatother
\numberwithin{equation}{section}
\newtheorem{theorem}{Theorem}[section]
\newtheorem{proposition}[theorem]{Proposition}
\newtheorem{corollary}[theorem]{Corollary}
\newtheorem{lemma}[theorem]{Lemma}
\theoremstyle{remark}
\newtheorem{remark}[theorem]{Remark}
\newcommand{\M}{\mathbb{M}}
\newcommand{\Tr}{\operatorname{Tr}}
\newcommand{\Real}{\operatorname{Re}}
\newcommand{\diag}{\operatorname{diag}}
\title[A noncommutative trapezoid inequality]{A noncommutative trapezoid inequality with applications to Heinz differences}
\author{Mohammad Sababheh}
\address{Program of Mathematics, Abdullah Al Salem University, Khaldiya, Kuwait City, Kuwait}
\address{Department of Basic Sciences, Princess Sumaya University for Technology, Amman, Jordan}
\email{sababheh@yahoo.com}
\thanks{ORCID (M. Sababheh): 0000-0002-1321-2702.}

\author{Jean-Christophe Bourin}
\address{Universit\'e Marie et Louis Pasteur, CNRS, LmB (UMR 6623), F-25000 Besan\c{c}on, France}
	\email{jean-christophe.bourin@umlp.fr}
\date{}
\begin{document}
\begin{abstract}
We prove a noncommutative trapezoid inequality: for a large class of operator
monotone functions $f$ on $(0,\infty)$ and all positive definite matrices $X,Y$,
with $P=\{f'(X)+f'(Y)\}/2$, we have
\[
 \|f(X)-f(Y)\|\leq\|P^{1/2}(X-Y)P^{1/2}\|
\]
for every unitarily invariant norm. For the trace norm, the inequality holds for
all operator monotone functions, and this property characterizes the trace norm
up to normalization. As an application, we obtain the sharp crossed-Heinz
difference inequality
\[
 \frac{p+r}{|p-r|}\|A^{p-r}-B^{p-r}\|
 \leq\|A^pB^{-r}-B^pA^{-r}\|
\]
for all positive definite matrices $A,B$, all scalars $p,r>0$ with $p\ne r$,
and all unitarily invariant norms.
\end{abstract}
\maketitle

\section{Introduction}

Let $\M_n$ be the algebra of $n\times n$ complex matrices and let
$\mathbb P_n$ denote the cone of positive definite matrices in $\M_n$.
Throughout, $\|\cdot\|$ stands for any unitarily invariant norm on
$\M_n$, i.e., $\|UXV\|=\|X\|$ for all $X\in\M_n$ and all unitary
$U,V\in\M_n$. We normalize all these norms by $\|\diag(1,0,\ldots,0)\|=1$.
For Hermitian matrices $X,Y$, we write $X\leq Y$
when $Y-X$ is positive semidefinite. For $A,B\in\mathbb P_n$ and
$t\in\mathbb R$, let
\[
 H_t=A^tB^{1-t}+A^{1-t}B^t,\qquad
 C_t=A^tB^{1-t}+B^tA^{1-t}.
\]
The classical Heinz inequality (see \cite{Bhatia,BD}) reads
\begin{equation}\label{heinzplus}
 \|H_t\|\leq\|A+B\|,\qquad 0\leq t\leq1.
\end{equation}
Motivated by \eqref{heinzplus}, the second author \cite[Question 4]{Bourin}
asked in 2009 whether
\begin{equation}\label{bourinq}
 \|C_t\|\leq\|A+B\|,\qquad 0<t<1.
\end{equation}
Kittaneh and Ricard \cite{KR} established \eqref{bourinq} for
$1/4\leq t\leq3/4$, while in \cite[Theorem 3.6]{SB} we showed that, in dimension two,
$\|C_t\|\leq\|H_t\|$ for $0<t<1$. The question was recently resolved
in all dimensions by Tian and Xu \cite[Theorem 1.1]{TX}.

Since $t\mapsto\|H_t\|$ is convex on $\mathbb R$, with equal values
at $t=0,1$, the ordinary Heinz inequality reverses outside the unit
interval, i.e., $\|A+B\|\leq\|H_t\|$ for $t\in\mathbb R\setminus(0,1)$. This motivated our recent work \cite[Corollaries 2.3 and 2.4]{BS}, in
which we proved the corresponding crossed-Heinz inequality
\begin{equation}\label{plus}
 \|A+B\|\leq\|\Real C_t\|\leq\|C_t\|,\qquad t\in\mathbb R\setminus(0,1),
\end{equation}
where $\Real T=(T+T^*)/2$.

Thus the ordinary and the crossed Heinz sums satisfy the same norm
comparisons with $A+B$ both inside and outside the unit interval.
It is natural to ask whether the same is true for the differences
\[
 K_t=A^tB^{1-t}-A^{1-t}B^t,\qquad
 D_t=D_t(A,B)=A^tB^{1-t}-B^tA^{1-t}.
\]
For the usual Heinz difference (see \cite[Proposition 4.7 and
(4.5)]{Kapil}), we have
\begin{align}
 \|K_t\|&\leq |2t-1|\|A-B\|,\qquad 0\leq t\leq1,\label{heinzminus}\\
 \|K_t\|&\geq |2t-1|\|A-B\|,\qquad t\in\mathbb R\setminus(0,1).\label{heinzrev}
\end{align}
The analogue of \eqref{heinzminus} for $D_t$ is false in general,
as $K_{1/2}=0$ while $D_{1/2}=A^{1/2}B^{1/2}-B^{1/2}A^{1/2}$
need not vanish. We therefore ask whether
\[
 |2t-1|\|A-B\|\stackrel{?}{\leq}\|D_t\|,\qquad t\in\mathbb R\setminus(0,1).
\]
We give an affirmative answer. In fact, we show that
\begin{equation}\label{goal}
 |2t-1|\|A-B\|\leq\|\Real D_t\|\leq\|D_t\|,
 \qquad t\in\mathbb R\setminus(0,1),
\end{equation}
with the best possible lower constant. Section~\ref{sec:heinz} gives an equivalent form with two exponents.

These inequalities are of interest in their own right, and also for the
methods they require. The proof of \eqref{plus} in \cite{BS} relies on
the geodesics associated with weighted geometric means, whereas that of
\eqref{goal} rests on a noncommutative trapezoid inequality,
Theorem~\ref{thm:trapezoid}, in the spirit of Joci\'c's mean value theorem.

Let us explain how the method arises. Since $D_{1-t}=-D_t^*$, it
suffices to consider $t>1$. As for \eqref{plus}, we start from a
product which contains the matrix to be estimated,
\begin{equation}\label{prod}
 (A^t-B^t)(A^{1-t}+B^{1-t})=A-B+D_t.
\end{equation}
Put $P=(A^{1-t}+B^{1-t})/2$. As $P>0$, this product is similar to $2Z$, where
$Z=P^{1/2}(A^t-B^t)P^{1/2}$ is Hermitian. Thus its eigenvalues are
real, and a Schur triangularization gives
\[
 2\|Z\|\leq\|A-B+\Real D_t\|\leq\|A-B\|+\|\Real D_t\|.
\]
Consequently, \eqref{goal} follows as soon as we know that
\begin{equation}\label{need}
 t\|A-B\|\leq\|Z\|.
\end{equation}
In \cite{BS} both factors of the corresponding product were positive.
Here $A^t-B^t$ can be indefinite, and another idea is required. We
regard \eqref{need} as a mean value inequality. Indeed, for
$f(x)=tx^{1/t}$, $X=A^t$ and $Y=B^t$, we have
\[
 f(X)-f(Y)=t(A-B),\qquad \frac{f'(X)+f'(Y)}2=\frac{A^{1-t}+B^{1-t}}2=P,
\]
so that \eqref{need} reads
\[
 \|f(X)-f(Y)\|\leq\|P^{1/2}(X-Y)P^{1/2}\|,\qquad P=\frac{f'(X)+f'(Y)}2.
\]
Theorem~\ref{thm:trapezoid} establishes this inequality whenever $f'>0$
is operator monotone decreasing. For the trace norm, it holds for every
operator monotone function, see Theorem~\ref{thm:trace}, and this property
characterizes the trace norm, see Proposition~\ref{prop:trace}.
For scalars we have the classical trapezoid inequality for the convex
function $f'$,
\begin{equation}\label{trap}
 f(x)-f(y)=\int_y^x f'(s)\,ds\leq(x-y)\,\frac{f'(x)+f'(y)}2,
 \qquad x\geq y>0.
\end{equation}

A natural candidate for proving \eqref{need} is Joci\'c's mean value
theorem, which asserts that
\[
 \|f(X)-f(Y)\|\leq\|f'(X)^{1/2}(X-Y)f'(Y)^{1/2}\|.
\]
For the above function $f$, this is $t\|A-B\|\leq\|K_{(1+t)/2}\|$, and we
recover \eqref{heinzrev}. However, the weights $f'(X)$ and $f'(Y)$ now
occur on opposite sides, whereas in \eqref{need} their mean occurs on both
sides, and the two bounds are not comparable in general. Theorem~\ref{thm:trapezoid}
is thus a companion of Joci\'c's theorem, adapted to \eqref{need}.

In the proof of Theorem~\ref{thm:trapezoid}, the positive and negative parts
of $f(X)-f(Y)$ are estimated separately, for the following reason. By operator
monotonicity, $X\leq V$ implies
\[
 f(X)-f(Y)\leq f(V)-f(Y).
\]
Such a one-sided estimate controls the positive eigenvalues of
$f(X)-f(Y)$, but gives no information on the negative ones. The latter
are controlled in the same way after exchanging $X$ and $Y$. Nothing is
lost in this separation, since the Ky Fan norms of a Hermitian matrix are
determined by its positive and negative parts, see \eqref{eq:split}. We
thus obtain \eqref{need}, and even a more precise form of \eqref{goal}
for the positive and negative parts of $A-B$.

\section{A noncommutative trapezoid inequality}\label{sec:trapezoid}

For $T\in\M_n$, let $s_1(T)\geq\cdots\geq s_n(T)$ be the eigenvalues
of $|T|=(T^*T)^{1/2}$. We denote the Ky Fan $k$-norm by
$\|T\|_{(k)}=\sum_{j=1}^k s_j(T)$ and the trace norm by
$\|T\|_1=\Tr|T|$. By the Ky Fan dominance theorem \cite{Bhatia},
$\|S\|\leq\|T\|$ for all unitarily invariant norms if and only if
$\|S\|_{(k)}\leq\|T\|_{(k)}$ for $1\leq k\leq n$.

We recall the matrix version of Joci\'c's mean value theorem
\cite[Theorem 4.4, (69)]{Jocic}. Joci\'c's proof, valid for Hilbert space
operators, combines the integral representation of operator monotone
functions with a Cauchy--Schwarz norm inequality for operator valued
integrals. For matrices we give a different argument, based on Schur
multiplication by the normalized L\"owner matrix and majorization.
It applies to functions on $(0,\infty)$ which need not extend
continuously to $0$, such as $-1/x$.
A related Schur product argument, with the L\"owner matrix itself,
is used in \cite{Ghazanfari} to bound $\|f(X)T-Tf(Y)\|$ by
$\max\{\|f'(X)\|_\infty,\|f'(Y)\|_\infty\}\|XT-TY\|$, where
$\|\cdot\|_\infty=s_1(\cdot)$. See also \cite{JLM}.

\begin{theorem}[Joci\'c]\label{jocic}
Let $f:(0,\infty)\to\mathbb R$ be operator monotone, that is,
$f(X)\leq f(Y)$ whenever $0<X\leq Y$ in any dimension.
For $X,Y\in\mathbb P_n$ and $T\in\M_n$,
\[
 \|f(X)T-Tf(Y)\|\leq
 \|f'(X)^{1/2}(XT-TY)f'(Y)^{1/2}\|.
\]
\end{theorem}
\begin{proof}
Recall that $f$ is continuously differentiable. We may assume that $f$ is
nonconstant, so that $f'>0$.
In eigenbases of $X$ and $Y$ write their eigenvalues as
$x_1,\ldots,x_n$ and $x_{n+1},\ldots,x_{2n}$, respectively.
Put $f^{[1]}(x,y)=(f(x)-f(y))/(x-y)$ for $x\ne y$ and
$f^{[1]}(x,x)=f'(x)$. Let $\Lambda=\diag(x_1,\ldots,x_{2n})$ and let
$E\geq0$ be the matrix with all entries $1$. Since
$f(\Lambda+\varepsilon E)\geq f(\Lambda)$ for $\varepsilon>0$,
differentiating at $\varepsilon=0$ shows that the L\"owner matrix
$[f^{[1]}(x_i,x_j)]$ is positive semidefinite (see
\cite[Chapter V]{Bhatia}). Hence so is
\[
 R=\left[\frac{f^{[1]}(x_i,x_j)}{\sqrt{f'(x_i)f'(x_j)}}\right]_{i,j=1}^{2n},
\]
which has diagonal entries $1$. Therefore the Schur product map $\Phi(L)=R\circ L$
is positive, unital and trace preserving. If $L=L^*$ has decreasing
eigenvalues $\lambda_j(L)$, then
\[
 \sum_{j=1}^k\lambda_j(\Phi(L))
 =\max_{0\leq Q\leq I,\ \Tr Q=k}\Tr\Phi(Q)L
 \leq\sum_{j=1}^k\lambda_j(L),
\]
since $R$ is real and $0\leq\Phi(Q)\leq I$, $\Tr\Phi(Q)=k$.
Put $Z=f'(X)^{1/2}(XT-TY)f'(Y)^{1/2}$ and $W=f(X)T-Tf(Y)$,
written in the indicated bases. Entrywise multiplication gives
\[
 \Phi\left(\begin{pmatrix}0&Z\\Z^*&0\end{pmatrix}\right)
 =\begin{pmatrix}0&W\\W^*&0\end{pmatrix}.
\]
The $n$ largest eigenvalues of the two block matrices before and after applying $\Phi$ are the
singular values of $Z$ and $W$, respectively. This proves the result.
\end{proof}

For $t>1$ and $q=2t-1$, Theorem~\ref{jocic} with $T=I$,
$f(x)=x^{1/q}$, $X=A^q$ and $Y=B^q$ gives
\begin{equation}\label{ordinary}
 q\|A-B\|\leq\|A^{1-t}(A^q-B^q)B^{1-t}\|
 =\|A^tB^{1-t}-A^{1-t}B^t\|.
\end{equation}
This gives another proof of \eqref{heinzrev} for $t>1$. The remaining cases follow from $K_{1-t}=-K_t$ and the endpoint identities.
In \eqref{prod} the two weights occur on the same side. This leads us
to a different proof for the crossed difference. We shall return to
Theorem~\ref{jocic} in Section~\ref{sec:trace}.

For a Hermitian matrix $L$ let $L_\pm=(|L|\pm L)/2$.
A function $h$ on $(0,\infty)$ is called operator monotone decreasing if
$-h$ is operator monotone.
The main step towards our trapezoid inequality is the following trace
inequality, in which no order between the matrices is assumed.
\begin{lemma}\label{lem:trace}
Let $X,Y\in\mathbb P_n$ and let $f:(0,\infty)\to\mathbb R$ be differentiable with positive operator monotone decreasing derivative $f'$.
Put $P=(f'(X)+f'(Y))/2$. Then, for every $\lambda\geq0$,
\begin{equation}\label{eq:tail}
 \Tr\,\{f(X)-f(Y)-\lambda I\}_+
 \leq\Tr\,\{P^{1/2}(X-Y)P^{1/2}-\lambda I\}_+.
\end{equation}
\end{lemma}

In the sequel we put $F=f(X)-f(Y)$ and $Z=P^{1/2}(X-Y)P^{1/2}$. In the proof
we also write $g=f'$ and
\[
 M(T)=\frac{g(T)+g(Y)}2,\qquad T\in\mathbb P_n,
\]
so that $P=M(X)$. We first explain the idea in the case $\lambda=0$,
that is, for the trace inequality $\Tr F_+\leq\Tr Z_+$. Put
\[
 H=P^{-1/2}Z_+P^{-1/2},\qquad V=Y+H.
\]
Since $X-Y=P^{-1/2}ZP^{-1/2}\leq H$, we have $V\geq X$ and $V\geq Y$.
Thus $F\leq f(V)-f(Y)$, where the right side is positive semidefinite,
and the indefinite difference $X-Y$ is replaced by $V-Y=H\geq0$. For the
ordered pair $V\geq Y$ the trapezoid inequality holds under the trace, by
the convexity of $g$, as in the scalar case. Since $M(V)\leq M(X)=P$, we obtain
\[
 \Tr F_+\leq\Tr\,\{f(V)-f(Y)\}\leq\Tr HM(V)
 \leq\Tr HP=\Tr Z_+.
\]
For $\lambda>0$ we replace $Y$ by a matrix $W\geq Y$ at which the
trapezoid bound is exactly $\lambda I$, namely
$(W-Y)M(W)=\lambda I$, and we modify $V$ accordingly. The terms
involving $\lambda$ then cancel. Here $W$ is simply a function of $Y$,
whereas $V$ is obtained as a fixed point.

\begin{proof}[Proof of Lemma~\ref{lem:trace}]
\emph{Step 1. A trace inequality for ordered matrices.} We show that, for $V\geq W>0$ and $Y>0$,
\begin{equation}\label{inc}
 \Tr\,\{f(V)-f(W)\}\leq
 \Tr\,\{(V-Y)M(V)-(W-Y)M(W)\}.
\end{equation}
By the representation of positive operator monotone decreasing
functions \cite[Theorem 3.1]{AH},
\begin{align*}
 g(x)&=b+\int_{[0,\infty)}(x+s)^{-1}\,d\mu(s),\\
 f(x)-f(1)&=b(x-1)+\int_{[0,\infty)}\log\frac{x+s}{1+s}\,d\mu(s),
\end{align*}
where $b\geq0$ and $\mu$ is a positive measure with
$\int(1+s)^{-1}\,d\mu(s)<\infty$. For the functions used in Section~\ref{sec:heinz}, an
elementary proof is given in Remark~\ref{powers}. Recall that inversion is
order reversing and operator convex on $\mathbb P_n$, and that the logarithm
is operator monotone since
$\log x=\int_0^\infty\big((1+u)^{-1}-(x+u)^{-1}\big)\,du$.
Consequently, $f$ is operator monotone and $g$ is operator convex. Let $Dg(T)$ be the derivative of $g$
at $T\in\mathbb P_n$, which is a self-adjoint map for the trace inner
product, and put
\[
 \varphi(T)=\Tr\,(T-Y)M(T)-\Tr f(T).
\]
Since the derivative of $\Tr f$ at $T$ in the direction $K$ is
$\Tr g(T)K$, the derivative of $\varphi$ at $T$ in a direction
$K\geq0$ is
\begin{equation}\label{tangent}
 \tfrac12\Tr K\{g(Y)-g(T)-Dg(T)[Y-T]\}\geq0,
\end{equation}
by the tangent inequality for the operator convex function $g$.
Integrating along the segment from $W$ to $V$ gives
$\varphi(W)\leq\varphi(V)$, which is \eqref{inc}.

\smallskip
\emph{Step 2. Construction of $W$ and $V$.} Fix $\lambda\geq0$. We construct $V\geq X$ and $Y\leq W\leq V$ such that
the terms involving $\lambda$ in \eqref{inc} cancel. For $y>0$, the
function $w\mapsto(w-y)(g(w)+g(y))/2$ is continuous on $[y,\infty)$,
vanishes at $w=y$ and is not less than $(w-y)g(y)/2$. Hence it takes the
value $\lambda$. Applying this to the eigenvalues of $Y$, we obtain
$W\geq Y$, commuting with $Y$, such that, by the scalar trapezoid
inequality \eqref{trap},
\begin{equation}\label{eq:scalar}
 f(W)-f(Y)\leq(W-Y)M(W)=\lambda I.
\end{equation}
To construct $V$, put
\[
 H=P^{-1/2}(Z-\lambda I)_+P^{-1/2}.
\]
Then $X-Y\leq H+\lambda P^{-1}$ and
$\Tr HP=\Tr\,(Z-\lambda I)_+$. Let
\[
 \Psi(T)=Y+H+\lambda M(T)^{-1},\qquad
 U=Y+H+2\lambda g(Y)^{-1}.
\]
Since $g$ and inversion reverse order, $\Psi$ preserves order. Also
$Y+H\leq\Psi(T)\leq U$. Thus
\[
 U\geq\Psi(U)\geq\Psi^2(U)\geq\cdots\geq Y+H,
\]
and the limit $V$ of this sequence satisfies
\[
 V=Y+H+\lambda M(V)^{-1}.
\]
If $T\leq\Psi(T)$, then $T\leq U$, hence $T\leq\Psi^j(U)$ for all $j\geq0$,
and so $T\leq V$. This applies to $T=X$, and also to $T=W$, since
$\Psi(W)=W+H$ by \eqref{eq:scalar}. Therefore $V\geq X$ and $V\geq W$.

\smallskip
\emph{Step 3. Conclusion.} Since $f(X)\leq f(V)$, it follows from
\eqref{eq:scalar} that $F-\lambda I\leq f(V)-f(W)$, with the right
side positive semidefinite. Since $\Tr L_+=\max_{0\leq C\leq I}\Tr CL$ for every
Hermitian matrix $L$, we obtain from \eqref{inc} and the equations defining $V$
and $W$
\begin{align*}
 \Tr\,(F-\lambda I)_+
 &\leq \Tr\,\{f(V)-f(W)\}\\
 &\leq \Tr\,\{(V-Y)M(V)-(W-Y)M(W)\}\\
 &=\Tr HM(V)\\
 &\leq\Tr HP=\Tr\,(Z-\lambda I)_+.
\end{align*}
The two terms $n\lambda$ cancel. The last inequality
follows from $M(V)\leq M(X)=P$ and $H\geq0$.
This proves \eqref{eq:tail}.
\end{proof}

For a Hermitian matrix $L$, put $S_0(L)=0$ and, for $1\leq k\leq n$, let
\begin{equation}\label{eq:sk}
 S_k(L)=\sum_{j=1}^k s_j(L_+)
 =\max_{\substack{0\leq C\leq I\\ \Tr C\leq k}}\Tr CL
 =\min_{\lambda\geq0}\{k\lambda+\Tr\,(L-\lambda I)_+\}.
\end{equation}
Indeed, diagonalizing $L$, the maximum is attained by selecting up
to $k$ largest positive eigenvalues, and the minimum is attained at
$\lambda=s_k(L_+)$. In particular, $S_k$ is increasing and subadditive.
Moreover, selecting the $k$ largest absolute eigenvalues of $L$ gives
\begin{equation}\label{eq:split}
 \|L\|_{(k)}=\max_{0\leq j\leq k}\{S_j(L)+S_{k-j}(-L)\}.
\end{equation}

We can now state the matrix version of the trapezoid inequality \eqref{trap}.

\begin{theorem}\label{thm:trapezoid}
Let $X,Y\in\mathbb P_n$ and let $f:(0,\infty)\to\mathbb R$ be differentiable with positive operator monotone decreasing derivative $f'$.
Put $P=(f'(X)+f'(Y))/2$. Then, for every unitarily invariant norm,
\begin{equation}\label{eq:major}
 \|f(X)-f(Y)\|\leq\|P^{1/2}(X-Y)P^{1/2}\|.
\end{equation}
\end{theorem}
\begin{proof}
By Lemma~\ref{lem:trace} and \eqref{eq:sk}, we have
$S_k(F)\leq S_k(Z)$ for $1\leq k\leq n$. Interchanging $X$ and $Y$ leaves $P$
unchanged and replaces $F,Z$ by $-F,-Z$. Hence also $S_k(-F)\leq S_k(-Z)$.
These are the inequalities $\|F_\pm\|_{(k)}\leq\|Z_\pm\|_{(k)}$, and with
\eqref{eq:split} they give $\|F\|_{(k)}\leq\|Z\|_{(k)}$. The Ky Fan dominance
theorem now yields \eqref{eq:major}.
\end{proof}

The positive and negative parts can also be compared separately.

\begin{proposition}\label{prop:signed}
Let $X,Y,f$ and $P$ be as in Theorem~\ref{thm:trapezoid}. Then, for every unitarily
invariant norm,
\begin{equation}\label{eq:signed}
 \|\{f(X)-f(Y)\}_\pm\|\leq\|\{P^{1/2}(X-Y)P^{1/2}\}_\pm\|.
\end{equation}
If $f'$ is nonconstant, this inequality is strict, for either sign, whenever the
corresponding part of $X-Y$ is nonzero.
\end{proposition}
\begin{proof}
In the preceding proof we have seen that $\|F_\pm\|_{(k)}\leq\|Z_\pm\|_{(k)}$ for
$1\leq k\leq n$. By Ky Fan dominance, this is \eqref{eq:signed}. We now establish the
strictness. We keep the notation of the proof of Lemma~\ref{lem:trace} and suppose
that $g$ is nonconstant.

\smallskip
\emph{Step 1. The inequality \eqref{inc} is strict for $V\ne W$.} Indeed,
$\mu\ne0$, and for the function $(x+s)^{-1}$ the term in braces in
\eqref{tangent} is
\[
 T_s^{-1}(T-Y)Y_s^{-1}(T-Y)T_s^{-1},\qquad T_s=T+sI,\quad Y_s=Y+sI.
\]
Let $K=V-W$ and $T=W+\theta K$, $0\leq\theta\leq1$. If equality holds in
\eqref{inc}, the nonnegative integrand $\Tr Q^*Q$, where
$Q=Y_s^{-1/2}(T-Y)T_s^{-1}K^{1/2}$, vanishes for $\mu$-almost every $s$
and all $\theta$, by continuity in $\theta$. Hence
$(T-Y)T_s^{-1}K=0$, that is, $T_s^{-1}K=Y_s^{-1}K$. Thus $T_s^{-1}K$ does
not depend on $\theta$, and differentiating gives $T_s^{-1}KT_s^{-1}K=0$.
Hence $KT_s^{-1}K=0$ and $K=0$.

\smallskip
\emph{Step 2. Conclusion.} Since $Z$ is congruent to $X-Y$, we have $Z_+\ne0$ if
and only if $(X-Y)_+\ne0$. Suppose that this is the case, that is,
$b_0=\lambda_{\max}(Z)>0$.
For $0\leq\lambda<b_0$, $H\ne0$ and
\[
 V-W=H+\lambda\big(M(V)^{-1}-M(W)^{-1}\big)\geq H.
\]
Thus \eqref{inc} gives strict inequality in \eqref{eq:tail}.
At $\lambda=b_0$ we have $H=0$, so $U$ and all the iterates $\Psi^j(U)$
commute with $Y$. Hence $V$ commutes with $Y$, $V>Y$ and $(V-Y)M(V)=b_0I$. As $g$ is strictly convex, \eqref{trap} is strict
and gives $F\leq f(V)-f(Y)<b_0I$.
For $\lambda=s_k(Z_+)<b_0$ use \eqref{eq:sk} and the strict
inequality in \eqref{eq:tail}. If $s_k(Z_+)=b_0$, then
$S_k(F)<kb_0=S_k(Z)$. Thus $\|F_+\|_{(k)}<\|Z_+\|_{(k)}$ for $1\leq k\leq n$,
so that $c\|F_+\|_{(k)}\leq\|Z_+\|_{(k)}$ for all $k$ and some $c>1$. By Ky Fan
dominance, $c\|F_+\|\leq\|Z_+\|$, and hence $\|F_+\|<\|Z_+\|$, for every
unitarily invariant norm. The negative parts follow by symmetry.
\end{proof}

\begin{remark}\label{powers}
In Section~\ref{sec:heinz} we only need $f'(x)=x^{-\alpha}$ with $0<\alpha\leq1$. For
$\alpha=1$, the measure $\mu$ is the Dirac mass at $0$. For $0<\alpha<1$, the substitution $s=xu$ gives
\[
 \int_0^\infty\frac{s^{-\alpha}}{x+s}\,ds
 =x^{-\alpha}\int_0^\infty\frac{u^{-\alpha}}{1+u}\,du .
\]
The last integral is finite and positive. This gives the representation of
$f'$ and, by integration, that of $f$. It also shows that $x^{-\alpha}$ is
operator monotone decreasing. Thus the results of Section~\ref{sec:heinz}
do not depend on L\"owner's integral representation.
\end{remark}

Let us compare the bound $\|F\|\leq\|Z\|$ in \eqref{eq:major} with Joci\'c's
theorem. By Theorem~\ref{jocic}, we have $\|F\|\leq\|J\|$, where
$J=f'(X)^{1/2}(X-Y)f'(Y)^{1/2}$.
In general, the two bounds $\|Z\|$ and $\|J\|$ cannot be ordered
uniformly over all unitarily invariant norms. For instance, take
$f(x)=2\sqrt{x}$, $X=A^2$, $Y=B^2$, where
\[
 A=\begin{pmatrix}2&0\\0&10\end{pmatrix},\qquad
 B=\begin{pmatrix}1&2\\2&12\end{pmatrix}.
\]
The eigenvalues of $Z$ are $157/20,-31/4$, while those of $JJ^*$ are
$(1043\pm3\sqrt{11321})/20$. Thus
\[
 \|Z\|_\infty<\|J\|_\infty,\qquad
 \|J\|_1<\|Z\|_1.
\]
We also mention that, if $f'$ is convex, the mean value trace inequality of
Mackey et al.\ \cite[Lemma 3.4]{Mackey}, with the identity as the
increasing function, gives
\[
 \Tr\,(X-Y)F\leq\Tr\,(X-Y)^2P
\]
(see also Chen and Tropp \cite[Proposition 7.2]{CT}).
Under the stronger assumption on $f'$ in Theorem~\ref{thm:trapezoid},
\eqref{eq:signed} for the Ky Fan norms compares the sums of the $k$ largest eigenvalues
of each of the two parts, for every $k$.

Theorem~\ref{thm:trapezoid} extends to positive semidefinite matrices.

\begin{corollary}\label{cor:semidefinite}
Let $f:[0,\infty)\to\mathbb R$ be continuous, and differentiable on $(0,\infty)$ with
positive operator monotone decreasing derivative $f'$. Let $X,Y\in\M_n$ be positive
semidefinite. Put $f'(0)=\lim_{x\downarrow0}f'(x)$ if this limit is finite. Otherwise,
suppose that $\ker X=\ker Y$ and put $f'(0):=0$. Then, with $P=(f'(X)+f'(Y))/2$, for every
unitarily invariant norm,
\[
 \|f(X)-f(Y)\|\leq\|P^{1/2}(X-Y)P^{1/2}\|.
\]
\end{corollary}
\begin{proof}
If the limit is finite, then $f$ and $f'$ are continuous on $[0,\infty)$. Apply
Theorem~\ref{thm:trapezoid} to $X+\varepsilon I$, $Y+\varepsilon I$ and let
$\varepsilon\downarrow0$. Otherwise, we may assume that $X\ne0$. In an orthonormal basis
adapted to $\ker X=\ker Y$, we have $X=X_1\oplus0$ and $Y=Y_1\oplus0$ with $X_1,Y_1$ positive
definite. Both $f(X)-f(Y)$ and $P^{1/2}(X-Y)P^{1/2}$ are then the direct sums with $0$ of the
corresponding matrices for $X_1,Y_1$, and Theorem~\ref{thm:trapezoid} applies.
\end{proof}

\begin{remark}\label{rem:kernels}
In the setting of Corollary~\ref{cor:semidefinite}, suppose that $f'(x)\to\infty$ as
$x\downarrow0$ and $\ker X\ne\ker Y$. Then
Theorem~\ref{thm:trapezoid} for $X_\varepsilon=X+\varepsilon I$ and
$Y_\varepsilon=Y+\varepsilon I$ becomes trivial as $\varepsilon\downarrow0$, since its
right-hand side tends to $\infty$. Indeed, by symmetry, we may take a unit vector $u$ with $Xu=0$
and $Yu\ne0$. Let $P_\varepsilon=(f'(X_\varepsilon)+f'(Y_\varepsilon))/2$ and
$Z_\varepsilon=P_\varepsilon^{1/2}(X-Y)P_\varepsilon^{1/2}$. Since
$P_\varepsilon\geq f'(X_\varepsilon)/2$, we have
$u^*P_\varepsilon^{-1}u\leq2/f'(\varepsilon)$. Testing $Z_\varepsilon$ at the vector
$P_\varepsilon^{-1/2}u$ gives
\[
 \|Z_\varepsilon\|\geq\|Z_\varepsilon\|_\infty
 \geq\frac{|u^*(X-Y)u|}{u^*P_\varepsilon^{-1}u}
 \geq\frac{f'(\varepsilon)}2\,u^*Yu\longrightarrow\infty.
\]
\end{remark}

\section{Heinz difference inequalities}\label{sec:heinz}

We now apply the results of Section~\ref{sec:trapezoid} to the crossed-Heinz difference.
The estimate \eqref{eq:signed} allows us to remove the term $A-B$ in
\eqref{prod} without losing the sharp constant, and to treat the
positive and negative parts separately.

\begin{theorem}\label{main}
Let $A,B\in\mathbb P_n$ and $p,r>0$, $p\ne r$. Then, for every
unitarily invariant norm,
\begin{equation}\label{mainineq}
 \frac{p+r}{|p-r|}\,\|A^{p-r}-B^{p-r}\|
 \leq\|\Real(A^pB^{-r}-B^pA^{-r})\|
 \leq\|A^pB^{-r}-B^pA^{-r}\|.
\end{equation}
The constant $(p+r)/|p-r|$ is best possible for each norm, even when
$\Real(A^pB^{-r}-B^pA^{-r})$ is replaced by $A^pB^{-r}-B^pA^{-r}$,
and the first inequality is strict if $A\ne B$. More precisely, with
$E=A^{p-r}-B^{p-r}$, $D=A^pB^{-r}-B^pA^{-r}$ and
$\varepsilon=(p-r)/|p-r|$, we have, for every unitarily invariant norm,
\[
 \frac{p+r}{|p-r|}\,\|E_\pm\|\leq\|(\varepsilon\Real D)_\pm\|.
\]
\end{theorem}
\begin{proof}
It suffices to consider $p>r$. Indeed, replacing $(A,B,p,r)$ by
$(A^{-1},B^{-1},r,p)$ leaves $E$ unchanged and replaces $D$ by $-D^*$.
The signed assertion then follows since $\Real(-D^*)=-\Real D$.

Put $a=(p-r)/p$. Apply Proposition~\ref{prop:signed} with
\[
 X=A^p,\quad Y=B^p,\quad f(x)=x^a/a,\quad f'(x)=x^{-r/p}.
\]
Since $0<r/p<1$, $f'$ is operator monotone decreasing. We have
$F=E/a$, $P=(A^{-r}+B^{-r})/2$ and $Z=P^{1/2}(X-Y)P^{1/2}$. Thus
\[
 2P^{-1/2}ZP^{1/2}=(A^p-B^p)(A^{-r}+B^{-r})=E+D.
\]
As in \cite{BS}, choose a unitary $U$ such that $U^*(E+D)U$ is
upper triangular. Its diagonal entries are the real eigenvalues of
$2Z$. Denoting the diagonal part by $\diag$, we obtain from
\eqref{eq:signed} and \eqref{eq:sk}, for $\delta=1,-1$,
\begin{align*}
 \frac{2p}{p-r}S_k(\delta E)&\leq 2S_k(\delta Z)
 =S_k\big(\diag(U^*\delta(E+\Real D)U)\big)\\
 &\leq S_k(\delta(E+\Real D))
 \leq S_k(\delta E)+S_k(\delta\Real D).
\end{align*}
The second inequality follows by restricting the maximum in
\eqref{eq:sk} to diagonal matrices in the chosen basis. Consequently,
\begin{equation}\label{signed}
 \frac{p+r}{p-r}S_k(\delta E)\leq S_k(\delta\Real D).
\end{equation}
By Ky Fan dominance, this proves the signed assertion.
If $S_k(\delta E)>0$, then $S_k(\delta Z)>0$ and the first inequality
in the preceding computation is strict.

By \eqref{eq:split}, the inequalities \eqref{signed} yield
\[
 \frac{p+r}{p-r}\|E\|_{(k)}\leq\|\Real D\|_{(k)}
 \leq\tfrac12(\|D\|_{(k)}+\|D^*\|_{(k)})=\|D\|_{(k)}.
\]
If $A\ne B$, then $E\ne0$ and at least one term of each maximizing
sum for $E$ is positive. Thus
\[
 c=\min_{1\leq k\leq n}\frac{\|\Real D\|_{(k)}}{\|E\|_{(k)}}
 >\frac{p+r}{p-r}.
\]
Ky Fan dominance gives $c\|E\|\leq\|\Real D\|\leq\|D\|$.
Finally, for $A=xI$, $B=I$,
\[
 \frac{\|D\|}{\|E\|}=\frac{\|\Real D\|}{\|E\|}
 =\frac{|x^p-x^{-r}|}{|x^{p-r}-1|}
 \longrightarrow\frac{p+r}{|p-r|}\qquad(x\to1).
\]
This proves the sharpness of the constant.
\end{proof}

In particular, taking $p=t$ and $r=t-1$ for $t>1$ gives
\[
 |2t-1|\|A-B\|\leq\|\Real(A^tB^{1-t}-B^tA^{1-t})\|
 \leq\|A^tB^{1-t}-B^tA^{1-t}\|.
\]
The case $t<0$ follows from $D_{1-t}=-D_t^*$, while $D_1=-D_0=A-B$.
The lower bound is strict if $A\ne B$ and $t\in\mathbb R\setminus[0,1]$. For $t=3$,
we obtain $5\|A-B\|\leq\|\Real(A^3B^{-2}-B^3A^{-2})\|$.

Conversely, for $p,r>0$, $p\ne r$, put
\[
 X=A^{p-r},\qquad Y=B^{p-r},\qquad t=\frac{p}{p-r}.
\]
Then $t\in\mathbb R\setminus[0,1]$, $|2t-1|=(p+r)/|p-r|$ and
$D_t(X,Y)=A^pB^{-r}-B^pA^{-r}$. Thus \eqref{goal} applied to $X,Y$
gives \eqref{mainineq}.

When the two exponents coincide, we obtain a logarithmic inequality.

\begin{corollary}\label{log}
Let $A,B\in\mathbb P_n$ and $p>0$. For every unitarily invariant norm,
\[
 2p\|\log A-\log B\|\leq\|\Real(A^pB^{-p}-B^pA^{-p})\|
 \leq\|A^pB^{-p}-B^pA^{-p}\|.
\]
The constant $2p$ is best possible, and the first inequality is strict if $A\ne B$.
\end{corollary}
\begin{proof}
The inequality follows by letting $r\to p$ in \eqref{mainineq}, since
$(A^u-B^u)/u\to\log A-\log B$ as $u\to0$. For strictness take
$X=A^p$, $Y=B^p$ and $f(x)=\log x$ in Proposition~\ref{prop:signed}.
Then $F=p(\log A-\log B)$ and
\[
 2P^{-1/2}ZP^{1/2}=(A^p-B^p)(A^{-p}+B^{-p})=A^pB^{-p}-B^pA^{-p}.
\]
For $A\ne B$, the same argument as in Theorem~\ref{main} gives
$2\|F\|<2\|Z\|\leq\|\Real(A^pB^{-p}-B^pA^{-p})\|$.
For sharpness take $A=xI$, $B=I$ and let $x\to1$.
\end{proof}

Corollary~\ref{log} also follows from the exponential metric increasing
inequality, a consequence of Thompson's log-majorization
\cite[Lemma 6]{Thompson}, see \cite[Corollary 2.12]{BL} and the discussion
following it. Another proof is given in \cite[Theorem 4]{EMI}.
Indeed, with $X=A^p$, $Y=B^p$ and $R=Y^{-1/2}XY^{-1/2}$,
\[
 2\|\log X-\log Y\|\leq 2\|\log R\|\leq\|R-R^{-1}\|
 \leq\|\Real(XY^{-1}-YX^{-1})\|.
\]
The second inequality follows from $2|\log x|\leq |x-x^{-1}|$.
It is strict for $R\ne I$, first for every Ky Fan norm and hence for
every unitarily invariant norm. The last inequality follows by Schur
triangularization since $Y^{1/2}(R-R^{-1})Y^{-1/2}=XY^{-1}-YX^{-1}$.

\section{The trapezoid inequality and the trace norm}\label{sec:trace}

As we saw in the proof of Lemma~\ref{lem:trace}, every function satisfying
the assumptions of Theorem~\ref{thm:trapezoid} is operator monotone.
Since Joci\'c's theorem holds for all operator monotone functions, it is
natural to ask whether \eqref{eq:major} does too. This is true for scalars.
Indeed, the $2\times2$ L\"owner matrices of $f$ are positive semidefinite
(see \cite[Chapter V]{Bhatia}, and \cite{Hansen} for an elegant presentation
of L\"owner's theory), so their determinants are nonnegative and, for $x>y>0$,
\[
 \frac{f(x)-f(y)}{x-y}\leq\sqrt{f'(x)f'(y)}\leq\frac{f'(x)+f'(y)}2.
\]

For matrices, the answer is positive for the trace norm.

\begin{theorem}\label{thm:trace}
Let $f$ be an operator monotone function on $(0,\infty)$, let $X,Y\in\mathbb P_n$
and put $P=(f'(X)+f'(Y))/2$. Then
\[
 \|f(X)-f(Y)\|_1\leq\|P^{1/2}(X-Y)P^{1/2}\|_1.
\]
\end{theorem}
\begin{proof}
We may assume that $f$ is nonconstant, so that $f'>0$.
Put $F=f(X)-f(Y)$, $Z=P^{1/2}(X-Y)P^{1/2}$ and
\[
 U=f'(X)^{1/2}P^{-1/2},\quad V=f'(Y)^{1/2}P^{-1/2},\quad
 W=\frac1{\sqrt2}\begin{pmatrix}U\\V\end{pmatrix}.
\]
Since $U^*U+V^*V=2I$, we have $W^*W=I$, and $WZW^*$ is unitarily
similar to $Z\oplus0$. Its off-diagonal block is $UZV^*/2$, where
$UZV^*=f'(X)^{1/2}(X-Y)f'(Y)^{1/2}$. Hence
Joci\'c's theorem and the majorization inequality of Li and Mathias
\cite[Theorem 2]{LM} for an off-diagonal block of a Hermitian matrix give
\begin{equation}\label{eq:spread}
 \|F\|_{(k)}\leq\|UZV^*\|_{(k)}\leq S_k(Z)+S_k(-Z),\qquad 1\leq k\leq n.
\end{equation}
Indeed, the $k$ largest and $k$ smallest eigenvalues of $Z\oplus0$
give the two terms on the right. For $k=n$ their sum is $\|Z\|_1$.
\end{proof}

For comparable matrices, the same proof gives all unitarily invariant norms.

\begin{corollary}\label{cor:ordered}
Let $f$ be an operator monotone function on $(0,\infty)$ and let
$X,Y\in\mathbb P_n$ with $X\geq Y$ or $Y\geq X$. Then the inequality of
Theorem~\ref{thm:trace} holds for every unitarily invariant norm.
\end{corollary}
\begin{proof}
We may again assume that $f'>0$. One of the terms on the right of
\eqref{eq:spread} vanishes, and their sum is $\|Z\|_{(k)}$. The Ky Fan
dominance theorem gives the assertion.
\end{proof}

Without an order assumption, \eqref{eq:major} fails in general,
even for matrices of order two. Take
$f(x)=-1/x$, $X=A^{-1}$ and $Y=B^{-1}$, where
\[
 A=\begin{pmatrix}252&21\\21&3\end{pmatrix},\qquad
 B=\begin{pmatrix}273&21\\21&2\end{pmatrix}.
\]
Then $\det A=315$, $\det B=105$ and $F=f(X)-f(Y)=B-A=\diag(21,-1)$.
With $P=(A^2+B^2)/2$, the Hermitian matrix $Z=P^{1/2}(X-Y)P^{1/2}$ is similar to
\[
 (X-Y)P=\begin{pmatrix}161/2&20/3\\-756&-127/2\end{pmatrix},
\]
whose eigenvalues are $41/2$ and $-7/2$. Hence
\[
 \|F\|_\infty=21>\frac{41}2=\|Z\|_\infty,\qquad
 \|F\|_2^2=442>\frac{865}2=\|Z\|_2^2.
\]
Here $\|\cdot\|_2$ denotes the Frobenius norm.
On the other hand, $\|F\|_1=22<24=\|Z\|_1$, in accordance with
Theorem~\ref{thm:trace}. However, $\Tr F_+=21>41/2=\Tr Z_+$. Thus the
trace norm inequality cannot be split into its positive and negative parts,
and Lemma~\ref{lem:trace} fails for general operator monotone functions,
even with $\lambda=0$.

In fact, a single function, continuous and bounded on $[0,\infty)$, singles out the trace norm.

\begin{proposition}\label{prop:trace}
Let $\|\cdot\|$ be a normalized unitarily invariant norm on $\M_n$, $n\geq2$.
If \eqref{eq:major} holds for all $X,Y\in\mathbb P_n$ with $f(x)=1-1/(1+x)$, then
$\|\cdot\|$ is the trace norm. Consequently, the trace norm is the only
normalized unitarily invariant norm on $\M_n$ for which \eqref{eq:major} holds
for all $X,Y\in\mathbb P_n$ and all operator monotone functions $f$ on $(0,\infty)$.
\end{proposition}
\begin{proof}
The second assertion follows from the first one and Theorem~\ref{thm:trace},
since $1-1/(1+x)$ is operator monotone. To prove the first one, let
$g(x)=1-1/(1+x)$ and $f(x)=-1/x$. For $X,Y\in\mathbb P_n$ and $\alpha>0$ such that
$\alpha X,\alpha Y>I$,
\[
 g(\alpha X-I)=I+\alpha^{-1}f(X),\qquad g'(\alpha X-I)=\alpha^{-2}f'(X),
\]
and similarly for $Y$. Thus replacing $(f,X,Y)$ by $(g,\alpha X-I,\alpha Y-I)$ multiplies both
sides of \eqref{eq:major} by $\alpha^{-1}$. Hence our assumption implies that \eqref{eq:major}
also holds for all $X,Y\in\mathbb P_n$ with $f(x)=-1/x$, and we work with this function. Write
$\|T\|=\Phi(s(T))$ with $s(T)=(s_1(T),\ldots,s_n(T))$
and $\Phi$ a symmetric gauge function \cite[Chapter IV]{Bhatia}.
Let $e_j$ be the vector with $j$ initial ones followed by zeros.
Since $\Phi(e_1)=1$, averaging the permutations of $|v|$
and using the triangle inequality give
\[
 \frac{\Phi(e_n)}n\|v\|_{\ell^1}\leq\Phi(v)\leq\|v\|_{\ell^1}.
\]
Suppose that $\Phi\ne\|\cdot\|_{\ell^1}$ and let $m$ be the first index
such that $\Phi(e_m)<m$. Thus $2\leq m\leq n$,
$\Phi(e_{m-1})=m-1$ and $\Phi(e_m)=m-\eta$ for some $\eta>0$.
For $y_1\geq\cdots\geq y_m\geq0$ and $y_j=0$ for $j>m$ we have
\begin{equation}\label{loss}
 \Phi(y)\leq\Phi(y-y_me_m)+y_m\Phi(e_m)
 \leq \|y\|_{\ell^1}-\eta y_m.
\end{equation}

We construct a $2\times2$ block for which the decrease of the first
singular value equals the increase of the second to leading order.
For small $t>0$, put
\[
 C=\begin{pmatrix}2/t^2&-t\\-t&t^4\end{pmatrix},\qquad
 L=\diag(1,-t^5),\qquad A=C-L,\quad B=C+L.
\]
Both matrices $A,B$ are positive definite, since their first diagonal
entries are positive and
\[
 \det A=t^2(1+2t-t^2-t^3),\qquad \det B=t^2(1-2t+t^2-t^3).
\]
Again take $X=A^{-1}$, $Y=B^{-1}$ and $f(x)=-1/x$. Then
$F/2=L$, $P=C^2+L^2$ and $Z/2$ is similar to $M=EP/2$, where $E=X-Y$.
Since $A^2+B^2=AB+BA+4L^2$ and
$\Tr(EAB)=\Tr(EBA)=2\Tr L$, we get
\[
 \Tr M=\Tr L+\Tr(EL^2)=1-2t^3+O(t^4),
\]
where, by inversion,
\[
 E_{11}=t^2\left(\frac{1+t}{1+2t-t^2-t^3}
       -\frac{1-t}{1-2t+t^2-t^3}\right)=-2t^3+O(t^4),
 \qquad E_{22}=O(t^{-4}).
\]
Moreover, $E=2A^{-1}LB^{-1}$, and hence
\[
 \det P=(\det C)^2+(C^2)_{22}+t^{10}(C^2)_{11}+t^{10}=t^2+O(t^4),
 \qquad
 \det M=\frac{-t^5\det P}{\det A\det B}=-t^3+O(t^5).
\]
The eigenvalues of $M$ have opposite signs. The quadratic formula gives
\[
 s(F/2)=(1,t^5),\qquad
 s(Z/2)=\big(1-t^3+O(t^4),\,t^3+O(t^4)\big).
\]

Adjoin to $(A,B)$, by direct sums, $m-2$ copies of $(t^{-2}-1,t^{-2}+1)$
and $n-m$ copies of $(1,1)$. Each of the former contributes $1$ to
$F/2$ and $(1+t^4)/(1-t^4)$ to $Z/2$. Thus, for the enlarged matrices,
$x=s(F/2)$ and $y=s(Z/2)$ satisfy
\[
 x\geq e_{m-1},\qquad y_m=t^3+O(t^4),\qquad
 \|y\|_{\ell^1}=m-1+O(t^4),\qquad y_j=0\quad(j>m).
\]
Since $\eta>0$ is fixed, \eqref{loss} and coordinatewise monotonicity give, for small $t>0$,
\[
 \Phi(y)\leq m-1-\eta t^3+O(t^4)<m-1=\Phi(e_{m-1})\leq\Phi(x),
\]
contrary to the assumption.
\end{proof}

For both $1-1/(1+x)$ and $-1/x$, \eqref{eq:major} thus fails for each Ky Fan $k$-norm,
$k<n$, and each Schatten $p$-norm, $1<p\leq\infty$.

With the trace norm fixed, we obtain a characterization of operator monotonicity.

\begin{corollary}\label{cor:monotone}
Let $f\in C^1((0,\infty),\mathbb R)$ with $f'\geq0$.
Then $f$ is operator monotone if and only if \eqref{eq:major} holds
in the trace norm for all $X,Y\in\mathbb P_n$ and all $n$.
\end{corollary}
\begin{proof}
The direct part is Theorem~\ref{thm:trace}. For the converse, apply \eqref{eq:major} to
$X+hH,X$ with $H\geq0$, divide by $h>0$ and let $h\downarrow0$.
By the divided difference formula \cite[Chapter V]{Bhatia},
\[
 \|Df(X)[H]\|_1\leq\Tr(f'(X)H)=\Tr Df(X)[H].
\]
Thus $Df(X)[H]\geq0$. Integrating along $X+sH$ gives $f(X+H)\geq f(X)$.
\end{proof}

For $f$ as in Corollary~\ref{cor:monotone} with $f'>0$, validity of \eqref{eq:major}
in the operator norm on $\M_n$ also implies matrix monotonicity of order $n$. Indeed, take the same limit in the
direction $K=f'(X)^{-1}-tH$, $H\geq0$. For small $t>0$,
\[
 \|I-tDf(X)[H]\|_\infty
 \leq\|I-tf'(X)^{1/2}Hf'(X)^{1/2}\|_\infty\leq1,
\]
since $Df(X)[f'(X)^{-1}]=I$. Hence again $Df(X)[H]\geq0$.

Finally, Theorem~\ref{thm:trace} also extends to positive semidefinite matrices.

\begin{corollary}\label{cor:tracesemidefinite}
Let $f:[0,\infty)\to\mathbb R$ be continuous, and operator monotone on $(0,\infty)$.
Let $X,Y\in\M_n$ be positive semidefinite. Put $f'(0)=\lim_{x\downarrow0}f'(x)$ if this
limit is finite. Otherwise, suppose that $\ker X=\ker Y$ and put $f'(0):=0$. Then, with
$P=(f'(X)+f'(Y))/2$,
\[
 \|f(X)-f(Y)\|_1\leq\|P^{1/2}(X-Y)P^{1/2}\|_1.
\]
\end{corollary}
\begin{proof}
Since $f$ is concave, $f'$ is decreasing and the limit exists in
$[0,\infty]$. The proof of Corollary~\ref{cor:semidefinite} applies, with
Theorem~\ref{thm:trace} in place of Theorem~\ref{thm:trapezoid}.
\end{proof}

\section*{Declarations}

\noindent\textbf{Conflict of interest.} The authors declare that they have no conflicts of interest.

\medskip

\noindent\textbf{Funding.} The authors received no specific funding for this work.

\medskip

\noindent\textbf{Data availability.} No datasets were generated or analyzed during the current study.

\medskip

\noindent\textbf{Author contributions.} The authors contributed to the conception of the work, the development
of the mathematical results, the proofs, and the preparation of the
manuscript.

\section*{Declaration of generative AI and AI-assisted technologies in the writing process}

During the preparation of this manuscript, the authors used
OpenAI ChatGPT and Anthropic Claude for language editing, literature
searches and numerical checks. These tools also helped
with the exposition, suggested simplifications in the proofs of
Lemma~\ref{lem:trace} and Theorem~\ref{thm:trapezoid}, and played a
crucial role in the proofs of Section~\ref{sec:trace}. The authors retained control over the mathematical development,
analysis and presentation of the results and take full responsibility for the
content of the manuscript.

\end{document}